\documentclass[10pt]{amsart}
\usepackage{amsmath, amssymb}
\usepackage{dsfont}
\usepackage{amscd}
\usepackage[mathscr]{euscript} 
\usepackage[all]{xy}
\usepackage{url}
\usepackage{stmaryrd}
\usepackage{comment}
\usepackage[retainorgcmds]{IEEEtrantools}
\usepackage{hyperref}
\usepackage{orcidlink}
\usepackage{graphicx}
\usepackage{mathtools}
\usepackage[dvipsnames]{xcolor}
\usepackage{centernot}
\usepackage{marvosym}
\usepackage{tikz}
\usepackage{tikz-cd}
\usetikzlibrary{calc, arrows.meta, positioning}
\usepackage{xspace}
\usepackage{bbm}
\usepackage[title]{appendix}

\usepackage{tkz-fct}
\usepackage{soul}
\usepackage{lineno}
\usepackage[T1]{fontenc}
\usepackage[utf8]{inputenc}

\usepackage[english]{babel}
\usepackage[autostyle]{csquotes}
\usepackage[shortlabels]{enumitem}
\usepackage[backend=biber, style=alphabetic, sorting=nyt, backref=true]{biblatex}
\allowdisplaybreaks 

\renewcommand{\rm}[1]{\mathrm{#1}}

\newcommand{\cA}{\mathcal{A}}

\newcommand{\cB}{\mathcal{B}}

\newcommand{\bbC}{\mathbb{C}}

\newcommand{\cN}{\mathcal{N}}

\newcommand{\cP}{\mathcal{P}}

\newcommand{\cU}{\mathcal{U}}

\newcommand{\sfV}{\mathsf{V}}

\newcommand{\sfW}{\mathsf{W}}

\newcommand{\bbZ}{\mathbb{Z}}

\newcommand{\ol}{\overline}
\newcommand{\wt}{\widetilde}

\title[Tame minimal flows]{The structure of tame minimal flows}

\subjclass[2020]{Primary 37B02, Secondary 37A15, 54H15}
\keywords{Tame flows, preflows, forcing and absoluteness.}

\author[D. M. HOFFMANN]{Daniel Max Hoffmann$^{\dagger}$\,
\orcidlink{0000-0002-4514-269X}}
\thanks{$^{\dagger}$SDG. The first author is supported
by the National Science Centre (Narodowe Centrum Nauki, Poland) 
grant no. 2021/43/B/ST1/00405,
and by the UW IDUB PSP no.~501-D110-20-0001381.}
\address{$^{\dagger}$
Instytut Matematyki\\
Uniwersytet Warszawski\\
Warszawa\\
Poland}
\email{daniel.max.hoffmann@gmail.com}
\urladdr{{https://sites.google.com/site/danielmaxhoffmann/}}

\author[A. Zucker]{Andy Zucker$^{\ddagger}$\,
\orcidlink{0000-0002-4278-7775}}
\thanks{$\ddagger$The second author is supported by NSERC grants RGPIN-2023-03269 and DGECR-2023-00412.}
\address{$^{\ddagger}$Department of Pure Mathematics, University of Waterloo, Waterloo, Ontario, Canada}
\email{a3zucker@uwaterloo.ca}

\date{\today}

 \DeclareMathOperator{\aut}{Aut} 
\DeclareMathOperator{\cl}{cl}

\DeclareMathOperator{\dom}{dom}

\DeclareMathOperator{\inv}{inv}

\DeclareMathOperator{\Prob}{Prob}

\newtheorem{theorem}{Theorem}[section]
\newtheorem{proposition}[theorem]{Proposition}
\newtheorem{lemma}[theorem]{Lemma}
\newtheorem{cor}[theorem]{Corollary}
\theoremstyle{definition}
\newtheorem{fact}[theorem]{Fact}
\newtheorem{definition}[theorem]{Definition}

\newtheorem{remark}[theorem]{Remark}
\newtheorem{question}[theorem]{Question}

\theoremstyle{remark}
\newtheorem*{theorem*}{Theorem}
\newtheorem*{cor*}{Corollary}

\theoremstyle{definition}
\theoremstyle{definition}

\theoremstyle{definition}

\theoremstyle{remark}

\newtheorem*{clm*}{Claim}

\AtEndEnvironment{proof}{\setcounter{clm}{0}}

\makeatletter
\providecommand*{\cupdot}{%
  \mathbin{%
    \mathpalette\@cupdot{}%
  }%
}
\newcommand*{\@cupdot}[2]{%
  \ooalign{%
    $\m@th#1\cup$\cr
    \sbox0{$#1\cup$}%
    \dimen@=\ht0 %
    \sbox0{$\m@th#1\cdot$}%
    \advance\dimen@ by -\ht0 %
    \dimen@=.5\dimen@
    \hidewidth\raise\dimen@\box0\hidewidth
  }%
}

\providecommand*{\bigcupdot}{%
  \mathop{%
    \vphantom{\bigcup}%
    \mathpalette\@bigcupdot{}%
  }%
}
\newcommand*{\@bigcupdot}[2]{%
  \ooalign{%
    $\m@th#1\bigcup$\cr
    \sbox0{$#1\bigcup$}%
    \dimen@=\ht0 %
    \advance\dimen@ by -\dp0 %
    \sbox0{\scalebox{2}{$\m@th#1\cdot$}}%
    \advance\dimen@ by -\ht0 %
    \dimen@=.5\dimen@
    \hidewidth\raise\dimen@\box0\hidewidth
  }%
}
\makeatother

\def\Ind#1#2{#1\setbox0=\hbox{$#1x$}\kern\wd0\hbox to 0pt{\hss$#1\mid$\hss}
\lower.9\ht0\hbox to 0pt{\hss$#1\smile$\hss}\kern\wd0}

\def\notind#1#2{#1\setbox0=\hbox{$#1x$}\kern\wd0
\hbox to 0pt{\mathchardef\nn=12854\hss$#1\nn$\kern1.4\wd0\hss}
\hbox to 0pt{\hss$#1\mid$\hss}\lower.9\ht0 \hbox to 0pt{\hss$#1\smile$\hss}\kern\wd0}

\usepackage{needspace}

\newcommand{\sub}{\subseteq}
\newcommand{\eps}{\varepsilon}
\newcommand{\Xeq}{X_{\mathrm{eq}}}
\newcommand{\wh}{\widehat}
\renewcommand{\inv}{^{-1}}
\renewcommand{\cl}[1]{\overline{#1}}
\renewcommand{\phi}{\varphi}

\theoremstyle{plain}
\newtheorem{prop}[theorem]{Proposition}
\newtheorem{corollary}[theorem]{Corollary}

\theoremstyle{definition}
\newtheorem{rem}[theorem]{Remark}

\begin{document}


\begin{abstract}
For any topological group $G$, we show that every minimal tame
$G$-flow admits the structure diagram obtained by Glasner in the
metrizable case~\cite[Theorem~5.3]{Glasner2}, with each almost
one-to-one map replaced by a highly proximal one.

For an arbitrary minimal $G$-flow $X$, without assuming tameness,
one may construct a commutative diagram of minimal $G$-flows
$$\xymatrix@C=3em@R=1.5em{
  & \widetilde X \ar[dl]_{\eta} \ar[dd]^{\pi}
  & X^* \ar[l]_{\theta^*} \ar[d]_{\iota}
        \ar@/^1.5pc/[dd]^{\pi^*} \\
  X & & Z \ar[d]_{\sigma} \\
  & Y & Y^* \ar[l]^{\theta} }$$
in which $\eta$ is a strongly proximal extension, $Y$ and $Y^*$
are strongly proximal flows, and $\theta$ and $\theta^*$ are
highly proximal. Both $\pi$ and its open shadow $\pi^*$ admit
relatively invariant measures, and $\sigma$ is the largest
equicontinuous extension of $Y^*$ below $\pi^*$.

If $X$ is \textbf{tame}, then so are $\widetilde X$ and $Y$. In this case
we prove that $\iota$ is highly proximal, $\pi^*$ is relatively
incontractible, and the relatively invariant measures for $\pi$
and $\pi^*$ are unique.

Our proof builds on the forcing and absoluteness methods developed
by Basso and the second author~\cite{BaZu}. We show that, when
formulated in terms of preflows, most steps in Glasner's original
proof correspond to $\Delta_1$ properties in the L\'evy hierarchy.
\end{abstract}

\maketitle

\section{Introduction}
\label{sec:introduction}
Glasner~\cite[Problem~2.5]{Glasner1} asked whether every minimal
metrizable tame flow of an abelian group is a proximal extension
of an equicontinuous flow. Huang~\cite{Huang} and
Glasner~\cite[Theorem~5.1]{GLASNER_2007} showed that the
extension can be taken to be almost one-to-one, so that the flow
is almost automorphic. They also proved unique ergodicity.
For abelian groups, Kerr and Li%
~\cite[Corollary~7.16 and Theorem~7.19]{KerrLi} proved that,
even without metrizability, every minimal tame flow is uniquely
ergodic and is a highly proximal extension of an equicontinuous
flow. Glasner subsequently treated minimal metrizable tame flows
of arbitrary groups~\cite[Theorem~5.3 and Corollary~5.4]{Glasner2}.
His structure diagram involves an equicontinuous extension of a
strongly proximal flow. If the original flow admits an invariant
probability measure it is again almost automorphic and uniquely ergodic.
For minimal tame flows admitting an invariant probability measure,
the first author and Krupi\'nski~\cite[Theorem~4.2]{HoffKru1}
proved uniqueness of this measure without assuming metrizability.
In \cite{HoffKru2} it was also
showed that the map onto the maximal equicontinuous
factor is proximal and that pullback along this map is a unitary
isomorphism of the corresponding $L^2$-spaces.

Many of the flows studied in model-theoretic dynamics are nonmetrizable.
On the other hand, tameness has a precise model-theoretic counterpart.
By \cite[Corollary~5.8]{KrRz}, a first-order theory $T$ has \emph{NIP} (No Independence Property) if and only if the natural $\aut(M)$-flow $S_x(M)$ is tame for every model $M\models T$ and every finite tuple $x$ of variables.
Removing the metrizability assumption from Glasner's structure theorem allows us to apply it to the flows in NIP theories.
To illustrate this phenomena, let us recall recent progress on the revised Newelski's conjecture for groups definable in NIP structures.
\cite[\S 5]{CGK} used Glasner's theorem to prove this conjecture over countable models.
Basso and the second author~\cite[Theorems~11.7 and~11.9]{BaZu} removed the countability assumption by showing that the Ellis group of every minimal tame flow is Hausdorff in its $\tau$-topology.
Their characterization of minimal flows with Hausdorff Ellis group~\cite[Theorem~8.13]{BaZu} yields, for every minimal tame $G$-flow $X$, a diagram of minimal $G$-flows and factor maps
$$X \xleftarrow{\;\eta^*\;} X^*
\xrightarrow{\;\iota\;} Z
\xrightarrow{\;\sigma\;} Y^*
$$
in which $\eta^*$, $\iota$ and $Y^*$ are proximal and $\sigma$ is equicontinuous.
Then, \cite[Question~11.8]{BaZu}
asks whether one can require $\eta^*$ and $Y^*$ to be strongly proximal and $\iota$ to be irreducible.

For minimal metrizable tame flows, Glasner's structure theorem gives both the Hausdorffness result underlying the revised Newelski conjecture~\cite[Corollary~5.14]{CGK} and, in the presence of an invariant probability measure, the generalized Newelski conjecture~\cite[Corollary~4.11]{HoffKru2}. Both conclusions are now known to hold without the metrizability assumption: \cite[Theprem~11.7]{BaZu}
and \cite[Theorem~1.2]{HoffKru2}.
This suggested that a substantial part of Glasner's structure theorem itself might persist beyond the metrizable setting and provided further motivation fot the present work.

In this paper, we prove that for any topological group $G$, every minimal tame $G$-flow admits Glasner's structure diagram with higly proximal maps in place of the almost one-to-one maps (Theorem~\ref{thm:Main}).

\subsection{Background and notation}
All groups and spaces in this paper are Hausdorff unless otherwise mentioned. Throughout, we fix a topological group $G$. A \emph{$G$-flow} is a compact space $X$ equipped with a continuous action $a\colon G\times X\to X$. We typically write $g\cdot x$ or $gx$ for $a(g, x)$. Given $G$-flows $X$ and $Y$, a \emph{$G$-map} $\phi\colon X\to Y$ is a continuous, $G$-equivariant map; a surjective $G$-map is called a \emph{factor map}. A \emph{subflow} of a $G$-flow $X$ is a nonempty, closed, $G$-invariant subspace. A $G$-flow $X$ is \emph{minimal} if every orbit is dense, equivalently if the only subflow of $X$ is $X$ itself. Note that factors of minimal flows are minimal, and any $G$-map between minimal flows is a factor map. For a factor map $\pi\colon X\to Y$ put
\[
R(\pi)=\{(x,x')\in X\times X : \pi(x)=\pi(x')\}.
\]
Generally, given a binary relation $R$ on a set $X$ and $x\in X$, we put $R[x] = \{x'\in X: (x, x')\in R\}$. For compact $X$, we write $\Prob(X)$ for the space of regular Borel probability measures on $X$ equipped with the weak$^*$ topology. We often identify $X\subseteq \Prob(X)$ with the closed subspace of Dirac measures, though given $x\in X$, we can still write $\delta_x$ to emphasize that we view it as a member of $\Prob(X)$. If $X$ is a $G$-flow, the action continuously and affinely extends to $\Prob(X)$. Any $G$-map $\phi\colon X\to Y$  or $X\to \Prob(Y)$ continuously extends to a $G$-map $\phi_*\colon \Prob(X)\to \Prob(Y)$.

\begin{definition}\label{def:basic}
Let $X$ and $Y$ be minimal flows and $\pi\colon X\to Y$ a $G$-map.
\begin{itemize}
\item \textbf{Tame.} $X$ is \emph{tame} if every element of the enveloping semigroup is a \emph{fragmented map} \cite[Definitions 2.1 and 5.2]{GlasnerMegrelishvili2012}. Tameness is preserved under products, factors, subflows, and passage to $\Prob(X)$. \cite[Lemma 5.4 and Theorem 6.11]{GlasnerMegrelishvili2012}.
\item \textbf{RIM extension.} $\pi$ admits a \emph{relatively invariant measure} (or is \emph{RIM}) if there is a $G$-map $\lambda\colon Y\to\Prob(X)$ with $\pi_*\circ \lambda = \rm{id}_Y$. We call $\lambda$ a \emph{section} for $\pi$. It gives a $G$-equivariant operator
\[
P\colon C(X)\to C(Y),\qquad P(f)(y)=\int f\,d\lambda(y),
\]
with $P(h\circ \pi) = h$ for each $h\in C(Y)$. The existence of a positive $G$-equivariant operator $P\colon C(X)\to C(Y)$ with $P(h\circ \pi) = h$ for each $h\in C(Y)$ is equivalent to $\pi$ being RIM \cite[Proposition~3.1]{G75}. 

\item \textbf{Strongly proximal.} $\pi$ is \emph{strongly proximal} (SP) if whenever $\mu\in \Prob(X)$ is supported on a fiber of $\pi$, then there is a net $(g_i)_i$ from $G$ with $g_i\mu\to \delta_x$ for some $x\in X$.

\item \textbf{Highly proximal.} $\pi$ is \emph{highly proximal} (HP) if for every $y\in Y$, there is a net $(g_i)_i$ from $G$ with $g_i\cdot \pi^{-1}[y] = \pi^{-1}[g_iy]$ converging to a singleton in the Vietoris topology. 
Equivalently (since $X$ and $Y$ are assumed minimal),
$\pi$ is \emph{irreducible}, meaning that no proper closed
subset of $X$ maps onto $Y$, or, equivalently, that every
nonempty open subset of $X$ contains a fiber of $\pi$.
We have that HP implies SP.
When $X$ and $Y$ are metrizable, HP is the same as almost one-to-one.

\item \textbf{Equicontinuous extension.} $\pi$ is \emph{equicontinuous} if for every entourage $\eps$ of $X$ there is an entourage $\delta$ with $G(\delta\cap R(\pi))\sub\eps$. We recall that any compact space $X$ admits a unique uniform structure whose entourages are exactly those $\eps\subseteq X\times X$ which contain a neighborhood of the diagonal.


\item \textbf{Equicontinuous interpolation.}
The \emph{relative regionally proximal relation} of $\pi$ is
\[
Q(\pi)=\bigcap\{\cl{G(\alpha\cap R(\pi))} :
    \alpha\text{ is an entourage of }X\},
\]
and $S(\pi)$ is the smallest closed equivalence relation containing
$Q(\pi)$. Since $Q(\pi)$ is $G$-invariant, so is $S(\pi)$.
The quotient $X/S(\pi)\to Y$ is the largest equicontinuous
extension of $Y$ below $\pi$~\cite[Corollary~9, p.~100]{Aus88}.
When $Y$ is a point, $X/S(\pi)$ is the maximal equicontinuous
factor $\Xeq$.
If $\pi$ is open and RIM, then $S(\pi)=Q(\pi)$
by~\cite[Theorem~3.7]{AMVW84}.
Recall that minimality guarantees semi-openness of $\pi$
(i.e., the image of every nonempty open set has nonempty
interior)~\cite[Remark~1.7]{AMVW84}.
However, a RIM extension need not be open even when $X$ is
tame and $Y$ is strongly proximal~\cite[Theorem~1.2]{LR20}.

\item \textbf{RIM-shadow diagram.} A \emph{RIM-shadow diagram} for $\pi$ is a commutative diagram of minimal flows and $G$-maps placing a RIM extension above $\pi$ formed as follows. Choose $Q\subseteq \Prob(X)$ an affine subflow which is minimal-under-inclusion subject to the demand that $\pi_*[Q] = \Prob(Y)$. Set $\wt{Y} = \ol{\rm{ex}}(Q)$ and $\eta = \pi_*|_{\wt{Y}}\colon \wt{Y}\to Y$ ($\pi_*[\tilde{Y}]\subseteq Y$ follows by~\cite[Proposition~2.2(1)]{G75}). Let $\wt{X}$ be the unique minimal subflow of $X\times_{\pi, \eta} \wt{Y}$, and let $\wt{\eta}\colon \wt{X}\to X$ and $\wt{\pi}\colon \wt{X}\to \wt{Y}$ be the projections. Then $\eta$ and $\wt{\eta}$ are strongly proximal and  $\wt{\pi}$ is RIM \cite[Proposition~4.1]{G75}. If $\pi$ is RIM with section $\lambda$ and one chooses $Q = \lambda_*[\Prob(Y)]$ above, then $\wt{Y} = Y$ and $\wt{X} = X$. 
\begin{equation}\label{eq:rim-shadow}
\xymatrix@C=3em@R=3em{
 X \ar[d]_\pi
  & \wt{X} \ar[l]_{\wt{\eta}}^{\rm{SP}}
  \ar[d]_{\wt{\pi}}^{\text{RIM}}\\
  Y & \wt{Y} \ar[l]_\eta^{\rm{SP}} 
}
\end{equation}

\item \textbf{O-shadow diagram.} The \emph{O-Shadow diagram} of $\pi$ is a commutative diagram of minimal flows and $G$-maps placing an open extension above $\pi$ formed as follows. Let $Y^*$ be the unique minimal subflow of the closure of $\{\pi\inv(y):y\in Y\}$ in the hyperspace $2^X$ \cite[Lemma I.1]{AG77}, and let
\[
X^*=\{(x,F): x\in F\in Y^*\}.
\]
The maps $\theta\colon Y^*\to Y$ and $\theta^*\colon X^*\to X$ are HP, $X^*$ is minimal, and $\pi^*\colon X^*\to Y^*$ is open 
(e.g.  \cite[Chapter~IV, \S\S 3.3--3.5, pp.~112--113]{vdW86}). 
If $\pi$ is open, then $Y^*=Y$ and $X^*=X$.
\begin{equation}\label{eq:o-shadow}
\xymatrix@C=3em@R=3em{
 X \ar[d]_\pi
  & X^* \ar[l]_{\theta^*}^{\rm{HP}}
  \ar[d]_{\pi^*}^{\text{open}}\\
  Y & Y^* \ar[l]_\theta^{\rm{HP}} 
}
\end{equation}

\end{itemize}
\end{definition}

\subsection{Structure theorems}
We can now describe Glasner's structure theorem \cite{Glasner2}. 
Much of the construction survives for any minimal flow $X$,
so let us fix such $X$.
First form a RIM-shadow diagram above $X\to \{\cdot\}$, obtaining a minimal strongly proximal extension $\eta\colon \wt{X}\to X$, a minimal strongly proximal flow $Y$, and a RIM extension $\pi\colon \wt{X}\to Y$. 
Then form the O-shadow diagram for $\pi$, obtaining higly proximal $\theta^*\colon X^*\to \wt{X}$, highly proximal $\theta\colon Y^*\to Y$, and open RIM $\pi^*\colon X^*\to Y^*$ (\cite[Lemma 1.3]{Glasner2} is stated with a metrizability assumption, but the proof given there can easily be adapted to work without it). Then, via the equicontinuous interpolation,
break apart $\pi^*$ into $\iota\colon X^*\to Z$ and $\sigma\colon Z\to Y^*$ with $R(\iota) = S(\pi^*)$, so in particular $\sigma$ is equicontinuous. 
The diagram is below:
\begin{equation}
\xymatrix
{
& \boxed{\tilde{X}}  \ar[dd]_-\pi^-{\text{RIM}}  \ar[dl]^-{\eta}_-{\text{SP}} &&  X^* \ar[ll]_-{\theta^*}^-{\text{HP}} \ar[d]_-{\iota} \ar@/^2.5pc/[dd]_-{\pi^\ast}^{\substack{\text{open}\\\mathrm{RIM}}}\\
\boxed{X} & & & Z \ar[d]_-{\substack{\quad\sigma \\ \text{equic.}}} \\
& \boxed{Y} & & Y^* \ar[ll]_-\theta^-{\text{HP}}
}
\end{equation}
If additionally $X$ is tame, then,
by the closure properties of tame flows, both $\wt{X}$ and $Y$ are tame. 
Thus, all the flows in boxes above are tame

\begin{theorem}[Glasner, see~{\cite[Theorem~5.3]{Glasner2}}
and its proof]
\label{thm:Glasner}
Let $X$ be a minimal metrizable tame $G$-flow.
With the notation introduced above, the following hold:
\begin{enumerate}
    \item $\iota$ is HP.
    \item $\pi$ has a unique RIM section.
    \item $\pi^*$ is RIC has a unique RIM section.
\end{enumerate}
\end{theorem}

Under the hypotheses of Theorem~\ref{thm:Glasner},
all the flows in the diagram are metrizable.
Consequently, the highly proximal maps $\iota$, $\theta$
and $\theta^*$ are almost one-to-one.
The following is our main theorem,
the conclusions of Theorem~\ref{thm:Glasner} hold for every
minimal tame $G$-flow $X$, without any metrizability assumption:

\begin{theorem}
\label{thm:Main}
Let $G$ be any topological group and $(X,G)$ a tame minimal system. 
Then there exists a commutative diagram of minimal $G$-flows
and $G$-factors

\begin{equation}\label{red}
\xymatrix
{
& \boxed{\tilde{X}} \ar[dd]_\pi  \ar[dl]_\eta & X^* \ar[l]_-{\theta^*} \ar[d]^{\iota}
\ar@/^2.5pc/[dd]_-{\pi^\ast}\\
\boxed{X} & & Z \ar[d]^\sigma \\
& \boxed{Y} & Y^* \ar[l]^\theta
}
\end{equation}
where
\begin{enumerate}

\item
Boxed flows are tame.
\item
$\eta$ is strongly proximal.
\item
$\pi$ is RIM with unique section $\nu\colon Y\to \Prob(\wt{X})$
\item
$Y$ and $Y^*$ are strongly proximal.
\item
The maps $\theta$, $\theta^*$ and $\iota$ are irreducible.
\item
$\sigma$ is equicontinuous.
\item 
$\pi^*$ is open, RIC, and RIM with a unique section $\nu^*\colon Y^* \mapsto \Prob(X^*)$.
\end{enumerate}  
\end{theorem}

\begin{rem}
    \begin{enumerate}
        \item Glasner, on the way towards proving Theorem~\ref{thm:Glasner}, shows that in the metrizable case, $\pi$ is \emph{point distal}. For extensions between minimal metrizable flows, being point distal is equivalent to being an \emph{HPI extension} \cite[Corollary III.2]{AG77}. Theorem~\ref{thm:Main} shows that $\pi$ is HPI; however, without a metrizablilty assumption, HPI extensions need not be point distal.

        \item 
        That $\pi^*$ is RIC will follow from a more general statement: If $\sigma\colon Z\to Y$ and $\iota\colon X\to Y$ are extensions of minimal flows with $\sigma$ RIC (all equicontinuous extensions are RIC), $\iota$ HP, and $\pi = \sigma\circ \iota$ open, then $\pi$ is RIC. We quickly sketch the argument, using the characterization that $\pi$ is RIC iff $\pi$ is open and for every $1\leq n< \omega$, the set of \emph{almost periodic} points in $R^n(\pi) = \{(x_0,...,x_{n-1})\in X^n: \pi(x_0) = \cdots = \pi(x_{n-1})\}$ is dense. Here, a point in a flow is \emph{almost periodic} if it belongs to a minimal subflow.  The map $\iota$ induces a $G$-map $\iota^n\colon R^n(\pi)\to R^n(\sigma)$, and since $\iota$ is HP, $\iota^n$ is irreducible. By assumption, the almost periodic points of $R^n(\sigma)$ are dense in $R^n(\sigma)$, and each such point has some almost periodic $\iota^n$-preimage in $R^n(\pi)$. The closure of the almost periodic points of $R^n(\pi)$ is then a subflow $W$ with full $\iota^n$-image, hence the irreducibility of $\iota^n$ ensures that $W = R^n(\pi)$.
        
    \end{enumerate}
\end{rem}

The following immediate consequence of
Theorem~\ref{thm:Main} answers affirmatively
Question~11.8 of Basso and the second author~\cite{BaZu}.
More precisely, it shows that the structure diagram
from~\cite[Theorem~8.13(2)]{BaZu} can be chosen,
for every minimal tame flow, with the additional
properties requested there.
Concerning the broader question raised there,
Theorem~\ref{thm:Main} and Proposition~\ref{rem:main.comment}
also recover two further conclusions of Glasner's structure
theorem~\cite[Theorem~5.3]{Glasner2} in the nonmetrizable
setting, namely the uniqueness of the RIM sections of
$\pi$ and $\pi^*$ and the fiberwise measure-algebra
isomorphisms induced by $\iota$.

\begin{cor}\label{cor:main}
Let $G$ be any group and $(X,G)$ a minimal tame flow.
There exist minimal $G$-flows $X^*,Z,Y^*$ and factor maps
forming the diagram
\begin{equation}\label{eq:goal}
\xymatrix@C=3.5em@R=3em{
& X^*
  \ar[dl]^-{\eta^*}_-{\text{SP}}
  \ar[d]_-{\iota}^-{\text{HP}}
\\
X & Z
  \ar[d]_-{\sigma}^-{\text{equic.}}
\\
& Y^*
  \rlap{\quad\text{(SP)}.}
}
\end{equation}
Here $\eta^*$ is a strongly proximal extension,
$\iota$ is irreducible, $\sigma$ is an equicontinuous
extension, and $Y^*$ is strongly proximal.
\end{cor}

\begin{proof}
Take the flows $X^*,Z,Y^*$ and the maps $\iota,\sigma$
from Theorem \ref{thm:Main}, and put
$\eta^*:=\eta\circ\theta^*$.
The required properties follow directly from that theorem.
\end{proof}

\section{Preflows}

\textbf{Conventions on uniform spaces:} 
Similarly to \cite[\S 10]{BaZu},
we will view a uniform space $X$ as coming equipped with both a distinguished base $\cU_X$ of symmetric regular open entourages 
with $X\times X\in\cU_X$,
and a base for the topology on $X$ consisting of regular open sets,
given by:
$$\cB_X:=
\left\{\rm{Int}_X\left( \ol{\bigcup_{x\in F}U_x[x]}^{\,X} \right) \;\middle|\; \varnothing\neq F\in[X]^{<\omega},\ (U_x)_{x\in F}\in\cU_X^F\right\}.$$
Given $x\in X$, set $\cB_X(x):= \{U\in \cB_X: x\in U\}$.

Let $\cN_G$ be a fixed neighborhood basis of the identity
$e_G$ consisting of symmetric open sets.
\vspace{3 mm}

Our methods will involve viewing a given diagram of flows in various models of set theory. A key difficulty is that if $\sfV$ is our ground model of ZFC, $X\in \sfV$ is compact, and $\sfW\supsetneq \sfV$ is a forcing extension (which for us will always be a collapse), then in $\sfW$, $X$ will typically not be compact. However, equipping $X$ with its unique uniform structure in $\sfV$, this will generate a uniform structure in $\sfW$ which we can then complete to obtain a compact space $X^\sfW\in \sfW$, with $X\subseteq X^\sfW$ a dense subspace. This motivates the following definition.

\begin{definition}[Definition 10.2 of \cite{BaZu}]
    A \emph{$G$-preflow} is a (nonempty) precompact uniform space $X$ equipped with a $G$-action by uniform homeomorphisms so that for any entourage $\eps$ of $X$, there is $V\in \cN_G$ so that for all $x\in X$, $Vx\subseteq \eps[x] := \{x'\in X: (x, x')\in \eps\}$.

    Given preflows $X$ and $Y$, a \emph{preflow $G$-map} is a uniformly continuous, $G$-equivariant map $\phi\colon X\to Y$.
\end{definition}

If $X$ is a preflow, then its completion $\wh{X}$ is a $G$-flow, and given a preflow $G$-map $\phi\colon X\to Y$, it continuously extends to a $G$-map $\wh{\phi}\colon \wh{X}\to \wh{Y}$. One should think of preflows as exactly the dense, $G$-invariant subspaces of $G$-flows \cite[Lemma 10.3]{BaZu}. In particular, letting $C_u(X)$ denote the algebra of uniformly continuous complex-valued functions on $X$, we canonically have $C_u(X)\cong C(\wh{X})$. Given $\alpha\in \cU_X$ and $U\in \cB_X$, we write $\wh{\alpha} = \rm{Int}(\ol{\alpha})\subseteq \wh{X}\times \wh{X}$ and $\wh{U} = \rm{Int}(\ol{U})\subseteq \wh{X}$, and we agree to set $\cU_{\wh{X}} = \{\wh{\alpha}: \alpha\in \cU_X\}$ and $\cB_{\wh{X}} = \{\wh{U}: U\in \cB_X\}$. When there is no confusion, we will apply $G$-flow vocabulary to preflows and preflow $G$-maps to refer to properties that the completions/continuous extensions have. When phrased for preflows, many properties become $\Delta_1$ statements in the L\'evy hierarchy, hence absolute between transitive models of set theory.

\begin{fact}\label{fact:Levy_Background}
    Let $X$ and $Y$ be preflows and $\phi\colon X\to Y$ a preflow $G$-map. The following properties are $\Delta_1$ in the L\'evy hierarchy:
    \begin{itemize}
        \item 
        $X$ is minimal \cite[Lemma 10.4]{BaZu}.
        \item 
        $X$ is tame \cite[Proposition 11.4]{BaZu}.
        \item 
        $\phi$ is irreducible \cite[Proposition 10.14]{BaZu}.
            \end{itemize}
    Assuming additionally that $X$ and $Y$ are minimal,
    the following property is also $\Delta_1$ in the L\'evy hierarchy:
    \begin{itemize}
        \item 
        $\phi$ is equicontinuous \cite[Proposition 10.18]{BaZu}.
    \end{itemize}
\end{fact}

\noindent
The goal of this section is to add more $\Delta_1$ properties to the list above.

\subsection{Strong proximality and RIM}
We start by showing that being a strongly proximal extension is a $\Delta_1$ property. In the proof of the next proposition, given a preflow $X$ and $\vec{x}\in X^{<\omega}$, we write $x_i = \vec{x}(i)$. The group $G$ acts on $X^{<\omega}$ coordinatewise, and acts on $C_{u}(X)$ via $(g\cdot f)(x) = f(g^{-1}x)$. We can view members of $X^{<\omega}$ as codes for finitely supported probability measures taking rational values. Hence given $\vec{x}\in X^{<\omega}$ and $f\in C_{u}(X)$, we write 
        $$\vec{x}(f) =  \sum_{i< \dom(\vec{x})} \frac{f(x_i)}{\dom(\vec{x})}.$$
Probability measures coded by members of $X^{<\omega}$ are dense in $\Prob(\wh{X})$.

\begin{prop}
\label{Prop:StProx_Levy}
    Let $X$ and $Y$ be minimal preflows and $\pi\colon X\to Y$ a preflow $G$-map. Then the statement ``$\pi$ is strongly proximal'' is $\Delta_1$ in the L\'evy hierarchy.
\end{prop}

\begin{proof}
    We relativize a criterion for a flow to be strongly proximal due to Glasner \cite[Proposition 2.1, p.\ 92]{Glasner1976}. We will show that $\pi$ is strongly proximal iff:
    \begin{align*}
        &\forall \epsilon > 0\, \forall U\in \cB_X\, \exists F\in [G]^{<\omega}\, \exists \delta \in \cU_Y\, \forall y\in Y\, \forall \vec{x}\in \left(\pi^{-1}[\delta[y]]\right)^{<\omega}\, \exists g\in F\\
        &\text{such that the proportion of $i< \dom(\vec{x})$ with $gx_i\in U$ is at least $1-\epsilon$}.
    \end{align*}
    Observe that the conclusion of the above statement only depends on the finitely supported probability measure coded by $\vec{x}$. 
    
    First suppose the criterion holds, and let $\mu\in \Prob(\wh{X})$ be supported on a fiber $\wh{\pi}^{-1}[y]$ of $\wh{\pi}$ for some $y\in \wh{Y}$. Let $(\vec{x}^{(i)})_{i\in I}$ be a net from $X^{<\omega}$ whose coded measures converge to $\mu$. Fix $\epsilon > 0$ and $U\in \cB_X$. Let $F\in [G]^{<\omega}$ and $\delta \in \cU_Y$ be as guaranteed by the criterion. 
    Eventually, we must have $\vec{x}^{(i)}\in (\pi^{-1}[\delta[y']])^{<\omega}$ for some $y'\in Y$ very close to $y$. 
    Indeed, choosing $y'\in Y$ so that $y\in\wh{\delta}[y']$,
we may discard from each tuple the entries outside
$\pi^{-1}[\delta[y']]$ without affecting the weak$^*$ limit,
since their proportion tends to zero.

    Hence for all large enough $i\in I$, there is $g_i\in F$ with $(1-\epsilon)$-proportion of the sequence $g\cdot \vec{x}^{(i)}$ taking values in $U$. Since $F$ is finite, we can pass to a subnet where $g_i = g$ for some fixed $g\in F$. Then considering $\ol{U}\subseteq \wh{X}$, we have $(g\mu)(\ol{U})\geq 1-\epsilon$. Hence $\pi$ is strongly proximal.

    Conversely, suppose the criterion fails. Fix bad $\epsilon > 0$ and $U\in \cB_X$. For each $F\in [G]^{<\omega}$ and $\delta\in \cU_Y$, we can fix a bad $\vec{x}^{(F, \delta)}\in X^{<\omega}$. Viewing $[G]^{<\omega}\times \cU_Y$ as a directed set, pass to a convergent subnet of (the measures coded by) $(\vec{x}^{(F, \delta)})_{(F, \delta)}$, with limit $\mu$. Then $\mu$ is supported on a fiber of $\wh{\pi}$, but considering $\ol{X\setminus U}\subseteq \wh{X}$, we have $(g\mu)(\ol{X\setminus U})\geq \epsilon$ for every $g\in G$. Hence $\pi$ is not strongly proximal.
\end{proof}

Next, we address RIM extensions. While we are unable to show that being a RIM extension is $\Delta_1$, the next proposition suffices for our purposes.

\begin{prop}
\label{Prop:RIM_Levy}
    Let $\pi\colon X\to Y$ be a preflow $G$-map. Then the statement ``$\pi$ is RIM'' is $\Sigma_1$ in the L\'evy hierarchy, and the statement ``$\pi$ has at most one RIM section'' is $\Pi_1$.
\end{prop}

\begin{proof}
    For flows and $G$-maps, we have that $\pi$ is RIM iff there is a positive, $G$-equivariant operator $P\colon C(X)\to C(Y)$ such that $P(h\circ \pi) = h$ for all $h\in C(Y)$. For preflows, we instead work with $C_u(X)$ and $C_u(Y)$, and in general, we don't have a $\Delta_1$ definition of $C_u(X)$ from $X$. However, we can work with dense subalgebras; hence for preflows, $\pi$ is RIM iff for some some dense subfield $F\subseteq \bbC$ and some dense $F$-subalgebras $\cA_X\subseteq C_u(X)$ and $\cA_Y\subseteq C_u(Y)$ (i.e.\ separating points in $X$ and $Y$, respectively) with $\cA_Y\circ \pi\subseteq \cA_X$, there is a positive, $G$-equivariant, linear map $P\colon \cA_X\to C_u(Y)$ with $P(h\circ \pi) = h$ for all $h\in \cA_Y$. 

    Similarly, $\pi$ has at most one RIM section if for all $F$, $\cA_X$, and $\cA_Y$ as above and all pairs $P_0, P_1$ of positive, $G$-equivariant, $F$-linear maps satisfying $P_i(h\circ \pi) = h$ for all $h\in \cA_Y$, we have $P_0 = P_1$.
\end{proof}

\begin{question}
    Given a preflow $G$-map $\pi\colon X\to Y$, is the statement ``$\pi$ is RIM'' a $\Delta_1$ property?
\end{question}
It is not hard to show that the answer to the question is yes provided $Y = \{\cdot\}$, i.e.\ the property ``$X$ has an invariant regular Borel probability measure'' is $\Delta_1$.

\subsection{O-shadow diagram}
Next, we discuss the O-shadow diagram at the level of preflows. First, we discuss openness. The next lemma takes advantage of the fact that for a continuous map $\pi\colon X\to Y$ between compact spaces, $\pi$ is open iff the map $\pi^{-1}\colon K(Y)\to K(X)$ is continuous, where $K(Y)$ and $K(X)$ are the Vietoris spaces of closed subsets of $Y$ and $X$, respectively. $K(X)$ is compact, and we can describe its uniform structure as follows. Given $\alpha\in \cU_X$, define $\alpha_K\subseteq K(X)\times K(X)$ via 
$$\alpha_K := \{(A, B): \forall x\in A \, \alpha[x]\cap B\neq \emptyset \text{ and } \forall y\in B \, \alpha[y]\cap A\neq \emptyset\}.$$
We then take $\cU_{K(X)} = \{\alpha_K: \alpha\in \cU_X\}$. Motivated by this, when $X$ is a precompact uniform space and $\alpha\in \cU_X$, we define $\alpha_\cP\subseteq \cP(X)\times \cP(X)$ using the exact same definition as $\alpha_K$, just for arbitrary subsets of $X$.

\begin{lemma}\label{lem:Levy_Open}
    Given $\pi\colon X\to Y$ a uniformly continuous map between precompact uniform spaces, the statement ``$\wh{\pi}$ is open'' is $\Delta_1$.
\end{lemma}

\begin{proof}
    We will show that $\wh{\pi}$ is open iff
    \begin{align*}
        \forall \alpha\in \cU_X \exists \delta\in \cU_Y \forall U, V\in \cB_Y (U\cup V \text{ is $\delta$-small}\to (\pi^{-1}[U], \pi^{-1}[V])\in \alpha_\cP).   
    \end{align*}
    If $\wh{\pi}$ is open, then Vietoris continuity of $\wh{\pi}^{-1}$ implies the criterion above. Conversely, suppose the criterion holds. Towards showing that $\wh{\pi}$ is continuous, let $(y_i)_{i\in I}$ be a net from $Y$ with $y_i\to y\in \wh{Y}$. We have for any $z\in \wh{Y}$ that 
    $$\wh{\pi}^{-1}[z] = \bigcap \{\wh{\pi}^{-1}[\ol{U}]: U\in \cB_Y\text{ with }z\in \wh{U}\}.$$
    Also note for any $U\in \cB_Y$ that $\pi^{-1}[U]$ is dense in $\wh{\pi}^{-1}[\ol{U}]$. Fixing $\alpha\in \cU_X$, let $\delta\in \cU_Y$ be given by the criterion. For large enough $i\in I$, we can find $U, V\in \cB_Y$ with $y_i\in \wh{U}$, $y\in \wh{V}$, $(\wh{\pi}^{-1}[y_i], \wh{\pi}^{-1}[\ol{U}])\in \wh{\alpha}_K$, $(\wh{\pi}^{-1}[y], \wh{\pi}^{-1}[\ol{V}])\in \wh{\alpha}_K$, and $U\cup V$ $\delta$-small. The criterion then implies $(\wh{\pi}^{-1}[\ol{U}], \wh{\pi}^{-1}[\ol{V}])\in \wh{\alpha}_K$, so all together, we have $(\wh{\pi}^{-1}[y_i], \wh{\pi}^{-1}[y])\in \wh{\alpha}_K\circ \wh{\alpha}_K\circ \wh{\alpha}_K$. Since $\alpha$ was arbitrary, we are done.  
\end{proof}

The next step is to observe that given $\pi\colon X\to Y$ a $G$-map between minimal flows, the O-shadow diagram is the ``smallest'' diagram putting an open map over $\pi$. More precisely, consider a diagram $D$ of minimal flows
\begin{equation}
\xymatrix@C=3em@R=3em{
 X \ar[d]_\pi
  & X^* \ar[l]_{\theta^*}
  \ar[d]_{\pi^*}\\
  Y & Y^* \ar[l]_\theta
}
\end{equation}
with $\theta$ and $\theta^*$ HP and with $\pi^*$ open. We obtain a $G$-map $\theta^*_K\circ (\pi^*)^{-1}\colon Y^*\to K(X)$ (where $\theta^*_K$ is the $G$-map $K(X^*)\to K(X)$ induced by $\theta^*$) whose image is the unique minimal subflow of the Vietoris closure of $\{\pi^{-1}[y]: y\in Y\}$. 
Then $D$ is the O-shadow diagram of $\pi$ iff
$\theta^*_K\circ(\pi^*)^{-1}$ is an isomorphism
onto its image and $\theta^*$ is injective on
each fiber of $\pi^*$.

\begin{prop}
    \label{Prop:OShadow}
    Consider a diagram $D$ of minimal preflows and preflow $G$-maps as follows:
    \begin{equation}
\xymatrix@C=3em@R=3em{
 X \ar[d]_\pi
  & X^* \ar[l]_{\theta^*}
  \ar[d]_{\pi^*}\\
  Y & Y^* \ar[l]_\theta
}
\end{equation}
Letting $\wh{D}$ denote the corresponding diagram of completions and continuous extensions, then the statement ``$\wh{D}$ is the O-shadow diagram of $\wh{\pi}$'' is $\Delta_1$ in the L\'evy hierarchy.
\end{prop}

\begin{proof}
    $\wh{D}$ is the O-shadow diagram of $\wh{\pi}$ iff $\wh{\theta}$ and $\wh{\theta^*}$ are HP, $\wh{\pi^*}$ is open, 
     and both $(\wh{\theta^*},\wh{\pi^*})$ and $\wh{\theta^*}_K\circ(\wh{\pi^*})^{-1}$ are injective.
    Fact~\ref{fact:Levy_Background} and Lemma~\ref{lem:Levy_Open} 
    handle the first three conditions.
    Injectivity of $(\wh{\theta^*},\wh{\pi^*})$ is equivalent to $(\theta^*,\pi^*)$ being a uniform embedding, which is clearly $\Delta_1$.
    To see that $\wh{\theta^*}_K\circ (\wh{\pi^*})^{-1}$ is injective,
    we note that this holds iff the following criterion holds:
    \begin{align*}
        &\forall \epsilon\in\cU_{Y^*} \exists \alpha\in \cU_X\exists \delta\in \cU_{Y^*} \forall U, V\in \cB_{Y^*}\\ 
        &\Big(U, V \text{ $\delta$-small and }(U\times V)\cap \epsilon = \emptyset\to (\theta^*[(\pi^*)^{-1}[U]], \theta^*[(\pi^*)^{-1}[V]])\not\in \alpha_\cP\Big). \qedhere
    \end{align*}
\end{proof}

\subsection{Closed binary relations}
The last ingredient we will need is the ability to reason about the closed binary relations $R(\pi)$, $Q(\pi)$, and $S(\pi)$ at the level of preflows. The idea is to instead describe pairs $U, V$ of basic open sets such that $U\times V$ meets the given closed binary relation.
In the definition below, given open subsets $U$ and $V$ of a uniform space $X$, write $V\ll U$ if there is $\eps\in \cU_X$ with $\eps[V]\subseteq U$. Given open $U\subseteq X$ and $\alpha\in \cU_X$, call $U$ \emph{$\alpha$-small} if $U\subseteq \alpha[x]$ for some $x\in X$.

\begin{definition}
    Let $X$ and $Y$ be minimal preflows and $\pi\colon X\to Y$ be a preflow $G$-map. We define $R_{op}(\pi)$ and $Q_{op}(\pi)$  subsets of $\cB_X\times \cB_X$ as follows:
    \begin{itemize}
        \item $(U, V)\in R_{op}(\pi)$ iff there are $U', V'\in \cB_X$ with $U'\ll U$ and $V'\ll V$ such that for any $\delta\in \cU_Y$, there are $w\in U'$ and $x\in V'$ with $(\pi(w), \pi(x))\in \delta$. 
        \item 
        $(U, V)\in Q_{op}(\pi)$ iff there are $U', V'\in \cB_X$ with $U'\ll U$ and $V'\ll V$ such that for all $\alpha\in \cU_X$, there are $g\in G$ and $\alpha$-small $U'', V''\in \cB_X$ with $U''\subseteq U'$, $V''\subseteq V'$, $(U'', V'')\in R_{op}(\pi)$ and $g\cdot U''\times g\cdot V''\subseteq \alpha$.
    \end{itemize}
    Observe that both definitions are $\Delta_1$ (in fact $\Delta_0$). Also note that $(U, V)\in R_{op}(\pi)$ iff $(\wh{U}, \wh{V})\in R_{op}(\wh{\pi})$.
\end{definition}

\begin{prop}\label{prop:R_op}
    Suppose $X$ and $Y$ are minimal $G$-flows and $\pi\colon X\to Y$ is a $G$-map. Then given open $U, V\in \cB_X$, we have $(U, V)\in R_{op}(\pi)$ iff $(U\times V)\cap R(\pi)\neq \emptyset$. Similarly for $Q_{op}(\pi)$ and $Q(\pi)$.
\end{prop}

\begin{proof}
    For both $R$ and $Q$, the reverse direction is clear, and the forward direction is what requires work. For $R$, suppose $(U, V)\in R_{op}(\pi)$, witnessed by $U'\ll U$ and $V'\ll V$. For each $\delta\in \cU_Y$, fix $w_\delta\in U'$ and $x_\delta\in V'$ with $(\pi(w_\delta), \pi(x_\delta))\in \delta$. Treating $(w_\delta)_\delta$ and $(x_\delta)_\delta$ as nets, we may pass to common subnets making both convergent, with limits $w\in \ol{U'}\subseteq U$ and $x\in \ol{V'}\subseteq V$, respectively, and with $\pi(w) = \pi(x)$.

    For $Q$, suppose $(U, V)\in Q_{op}(\pi)$, witnessed by $U'\ll U$ and $V'\ll V$. For each $\alpha\in \cU_X$, fix witnesses $g_\alpha\in G$, $U''_\alpha\subseteq U'$, and $V''_\alpha\subseteq V'$. We can find $w\in \ol{U'}\subseteq U$ and $x\in \ol{V'}\subseteq V$ so that for any open $A\ni w$ and $B\ni x$, there are arbitrarily small $\alpha\in \cU_X$ with $U''_\alpha\subseteq A$ and $V''_\alpha\subseteq B$. Call such $\alpha\in \cU_X$ \emph{valid}. Hence for any open $A\ni w$, $B\ni x$, and valid $\alpha\in \cU_X$, taking advantage of what we just proved for $R_{op}(\pi)$, we have $(A\times B)\cap g_\alpha^{-1}\cdot (\alpha\cap R(\pi))\neq \emptyset$. Hence $(w, x)\in Q(\pi)$.
\end{proof}

In the situation of our main theorem, we will be considering an open RIM $G$-map $\pi^*$ between minimal flows, which ensures that $Q(\pi^*) = S(\pi^*)$ by \cite[Theorem~3.7]{AMVW84}. However, we take the opportunity to say something more general than needed and understand the closed equivalence relation generated by a closed binary relation at the level of precompact uniform spaces. 

\begin{definition}
    \label{Def:ClosedER}
    Fix $X$ a precompact uniform space. We say that $P\subseteq \cB_X\times \cB_X$ \emph{defines a closed symmetric reflexive relation} if all of the following hold:
    \begin{itemize}
        \item 
        \textbf{Monotone.} For all $U, U', V, V'\in \cB_X$, if  $(U', V')\in P$, $U'\subseteq U$, and $V'\subseteq V$, then $(U, V)\in P$. 
        \item 
        \textbf{Existence.} If $(U, V)\in P$, then there are $U', V'\in \cB_X$ with $U'\ll U$, $V'\ll V$ such that for all $\alpha\in \cU_X$, there are $\alpha$-small $U''\subseteq U'$ and $V''\subseteq V'$ with $(U'', V'')\in P$.
        \item \textbf{Reflexive.} For all $U\in \cB_X$, $(U, U)\in P$.
        \item \textbf{Symmetric.} For all $U, V\in \cB_X$, we have $(U, V)\in P$ iff  $(V, U)\in P$.
    \end{itemize}
    We say that $P$ \emph{defines a closed equivalence relation} if additionally $P$ satisfies:
    \begin{itemize}
    \item
        \textbf{Transitive.} For all $U, V\in \cB_X$, suppose there exists $U', V'\in \cB_X$ with $U'\ll U$ and $V'\ll V$ such that for all $\alpha\in \cU_X$, there is an $\alpha$-small $W\in \cB_X$ with $(U', W), (W, V')\in P$. Then $(U, V)\in P$.
    \end{itemize}
\end{definition}

\begin{lemma}
    Supppose $X$ is compact. If $P\subseteq \cB_X\times \cB_X$ defines a closed reflexive symmetric relation, then
    $$E_P:= \{(x, y)\in X\times X: \forall U\in \cB_X(x)\, \forall V\in \cB_X(y)\, (U, V)\in P\}$$ is a closed reflexive symmetric relation. If $P$ also satisfies the transitive property, then $E_P$ is an equivalence relation. For every $(U, V)\in P$, we have $(U\times V)\cap E_P\neq \emptyset$. 
    
    Conversely, if $E\subseteq X\times X$ is a closed reflexive symmetric relation, then
    $$P_E:= \{(U, V)\in \cB_X\times \cB_X: (U\times V)\cap E\neq \emptyset\}$$
    defines a closed reflexive symmetric relation. If $E$ is an equivalence relation, then $P_E$ defines a closed equivalence relation.
    
    Furthermore, whenever $P$ defines a closed reflexive symmetric relation, we have $P_{E_P} = P$, and whenever $E$ is a closed reflexive symmetric relation, we have $E_{P_E} = E$.
\end{lemma}

\begin{proof}
    First assume $P$ defines a closed reflexive symmetric relation. Then $E_P$ is clearly closed, reflexive, and symmetric. Suppose $P$ also satisfies the transitive property. For transitivity, suppose $(x, y), (y, z)\in E_P$. Fix $U\in \cB_X(x)$ and $V\in \cB_X(z)$. Then fix $U'\in \cB_X(x)$ and $V'\in \cB_X(z)$ with $U'\ll U$ and $V'\ll V$. For every $W\in \cB_X(y)$, we have $(U', W), (W, V')\in P$. Thus $(U, V)\in P$, and since $U\in \cB_X(x)$ and $V\in \cB_X(z)$ were arbitrary, we have $(x, z)\in E_P$.

    Now fix $(U, V)\in P$. The existence property of $P$, witnessed by $U'\ll U$ and $V'\ll V$, gives us $\alpha$-small $U''_\alpha\subseteq U'$ and $V''_\alpha\subseteq V$ with $(U''_\alpha, V''_\alpha)\in P$. Find points $w\in \ol{U'}\subseteq U$ and $x\in\ol{V'}\subseteq V$ such that for any $A\in \cB_X(w)$ and $B\in \cB_X(x)$, there are arbitrarily small $\alpha$ with $U''_\alpha\subseteq A$ and $V''_\alpha\subseteq B$. The monotone property then yields $(A, B)\in P$, and hence $(w, x)\in E_P$.   

    Now suppose $E\subseteq X\times X$ is a closed reflexive symmetric relation. Then $P_E$ clearly satisfies the monotone, existence, reflexive, and symmetric properties from the definition. Suppose $E$ is an equivalence relation. To check the transitive property for $P_E$, suppose $U, V\in \cB_X$ satisfy the assumptions, witnessed by $U'\ll U$, $V'\ll V$ and $W_\alpha$ ($\alpha\in \cU_X$). For each $\alpha\in \cU_X$, we can find $w_\alpha\in U'$, $x_\alpha, y_\alpha\in W_\alpha$, and $z_\alpha\in V'$ with $(w_\alpha, x_\alpha), (y_\alpha, z_\alpha)\in E$. Passing to convergent subnets with limits $w, x, y,$ and $z$, we have $w\in \ol{U'}\subseteq U$, $x = y$, $z\in \ol{V'}\subseteq V$, and $(w, x), (y, z)\in E$. Hence $(x, z)\in E$, so $(U, V)\in P_E$.

    Given $E\subseteq X\times X$ a closed reflexive symmetric relation, clearly $E_{P_E} \supseteq E$. If $(x, y)\not\in E$, then since $E$ is closed, there are $U\in \cB_X(x)$ and $V\in \cB_X(y)$ with $(U\times V)\cap E\neq \emptyset$, so $(x, y)\not\in E_P$. 
    
    Given $P\subseteq \cB_X\times \cB_X$ defining a closed reflexive symmetric relation, clearly $P_{E_P}\subseteq P$. If $(U, V)\not\in P_{E_P}$, then $(U\times V)\cap E_P = \emptyset$, hence $(U, V)\not\in P$.
\end{proof}

Given $X$ a precompact uniform space and  $P\subseteq \cB_X\times \cB_X$ defining a closed reflexive symmetric relation, we define the following transfinite sequence. Set $P_0 = P$. If $P_\alpha\subseteq \cB_X\times \cB_X$ has been defined and defines a closed symmetric relation, we set

\begin{align*}
    P_{\alpha+1} = \{(U, V)\in \cB_X\times &\cB_X: \,\, \exists n< \omega\, \exists U', V'\in \cB_X\text{ with }U'\ll U \text{ and } V'\ll V\\
    &\text{such that } \forall \alpha\in \cU_X \, \exists W_1,..., W_n\in \cB_X \text{ all $\alpha$-small with}\\
    &(U', W_1), (W_1, W_2),..., (W_{n-1}, W_n), (W_n, V')\in P_\alpha \}.
\end{align*}
If $\lambda$ is a limit ordinal and $P_\alpha$ has been defined for all $\alpha < \lambda$, we set 
$$P_\lambda = \bigcup_{\alpha < \lambda} P_\alpha.$$
Then for every ordinal $\alpha$,  $P_{\alpha}$ defines a closed reflexive symmetric relation. Note that for each $\alpha$, the definition of $P_\alpha$ is $\Delta_1$ in terms of $P_0$ \cite[]{Jech}. Since the sequence of $P_\alpha$ is increasing, there is some $\alpha$ with $P_\alpha = P_{\alpha+1}$. Notice that for such $\alpha$, $P_\alpha$ defines a closed equivalence relation. Thus we say that $P_\alpha$ \emph{defines the closed equivalence relation generated by $P_0$.} The next lemma justifies this terminology.

\begin{lemma}
    Suppose $X$ is compact. Writing $E_\alpha$ for $E_{P_\alpha}$, we have for every $\alpha$ that $E_{\alpha+1}$ is the closure of the transitive closure of $E_\alpha$, and for limit ordinals $\lambda$, $E_\lambda = \ol{\bigcup_{\alpha < \lambda} E_\alpha}$. For any $\alpha$ with $P_\alpha = P_{\alpha+1}$, we have that $E_\alpha$ is the closed equivalence relation generated by $E_0$.
\end{lemma} 

\begin{proof}
    The result for limit ordinals is clear. For successors, write $F$ for the closure of the transitive closure of $E_\alpha$, and form $P_F$. Clearly $P_F\subseteq P_{\alpha+1}$. In the other direction, suppose $(U, V)\in P_{\alpha+1}$, witnessed by $U'\ll U$ and $V'\ll V$ and $n< \omega$. If $n = 0$, then $(U, V)\in P_{\alpha}\subseteq P_F$, so assume $n\geq 1$. For each $\alpha\in \cU_X$, fix $W_{1, \alpha}$,... , $W_{n, \alpha}$ as guaranteed by membership in $P_{\alpha+1}$. We can find points $x_1,..., x_n\in X$ so that for any $U_i\in \cB_X(x_i)$ ($i\leq n$), there are arbitrarily small $\alpha$ with $W_{i, \alpha}\subseteq U_i$. Since $E_\alpha$ is closed, there are $w\in \ol{U'}\subseteq U$ and $y\in \ol{V'}\subseteq V$ with $(w, x_1), (x_1, x_2),..., (x_{n-1}, x_n), (x_n, y)\in E_\alpha$, implying that $(w, x)\in F$, so $(U, V)\in P_F$. 
\end{proof}

\begin{prop}\label{prop:ER_Generated}
    Let $P, P'\subseteq \cB_X\times \cB_X$ define closed reflexive symmetric relations. Then the statement ``$P'$ defines the closed equivalence relation generated by $P$'' is $\Delta_1$.
\end{prop}

\begin{proof}
    This follows from the absoluteness of transfinite recursion. The $\Sigma_1$ definition is given by saying that there is an ordinal $\alpha$ and a transinite sequence $P_0,..., P_{\alpha+1}$ defined as above with $P_\alpha = P_{\alpha+1} = P'$. The $\Pi_1$ definition is given by saying that for all ordinals $\alpha$ and sequences $P_0,...,P_{\alpha+1}$ defined as above, either $P_\alpha\subsetneq P_{\alpha+1}$ or $P_\alpha = P_{\alpha+1} = P'$.
\end{proof}

\begin{corollary}\label{Cor:Equi_Interp_Levy}
    Let $X$, $Y$, and $Z$ be preflows with preflow $G$-maps $\pi\colon X\to Y$, $\iota\colon X\to Z$, and $\sigma\colon Z\to Y$ with $\pi = \sigma\circ \iota$. Then the statement ``$R(\wh{\iota}) = S(\wh{\pi})$'' is $\Delta_1$.
\end{corollary}

\begin{proof}
    By Proposition~\ref{prop:R_op}, $R(\wh{\iota}) = S(\wh{\pi})$ iff $R_{op}(\iota)$ defines the equivalence relation generated by $Q_{op}(\pi)$, and this is $\Delta_1$ by Proposition~\ref{prop:ER_Generated}. 
\end{proof}

\section{Proof of Theorem~\ref{thm:Main}}

Fix a minimal tame flow $X$, and build the diagram indicated before the statement of Theorem~\ref{thm:Glasner}. Let $\kappa$ be the largest weight of any of the flows in said diagram (which in fact equals the weight of $X$). Let $\sfV$ be our ground model of set theory, and let $\sfW\supseteq \sfV$ be a forcing extension which collapses $\kappa$ to be countable. In $\sfW$, the flows from the diagram are in general no longer flows, but preflows, so let $X^\sfW$, etc.\ denote the completions of these preflows. In $\sfW$, these are all metrizable flows. 
\begin{equation}
\xymatrix
{
& \boxed{\tilde{X}^\sfW}  \ar[dd]_{\wh{\pi}}^{\text{RIM}}  \ar[dl]^{\wh{\eta}}_-{\text{SP}} &&  X^{*\sfW} \ar[ll]_-{\wh{\theta^*}}^{\text{HP}} \ar[d]_-{\wh{\iota}} \ar@/^2.5pc/[dd]_-{\wh{\pi^*}}^{\substack{\text{open}\\\mathrm{RIM}}}\\
\boxed{X^\sfW} & & & Z^\sfW \ar[d]_-{\substack{\quad\wh{\sigma} \\ \text{equic.}}} \\
& \boxed{Y^\sfW} & & Y^{*\sfW} \ar[ll]_{\wh{\theta}}^{\text{HP}}
}
\end{equation}
The boxed flows are tame by Fact~\ref{fact:Levy_Background}, and $\wh{\eta}$, $Y^\sfW$, and $Y^{*\sfW}$ are strongly proximal by Proposition~\ref{Prop:StProx_Levy}, while $\wh{\theta}$ and $\wh{\theta^*}$ are HP by Fact~\ref{fact:Levy_Background}. The maps $\wh{\pi}$ and $\wh{\pi^*}$ are RIM by Proposition~\ref{Prop:RIM_Levy}, while $\wh{\pi^*}$ is open by Lemma~\ref{lem:Levy_Open}. The map $\wh{\sigma}$ is equicontinuous by Fact~\ref{fact:Levy_Background}, and $\wh{\sigma}$ is the largest equicontinuous extension below $\wh{\pi^*}$ by Corollary~\ref{Cor:Equi_Interp_Levy}. 

By Proposition~\ref{Prop:OShadow}, the corresponding square is the O-shadow diagram of $\wh{\pi}$, and $\wh{\pi}$ can be obtained from a RIM-shadow diagram
above $\wt{X}^{\sfW}\to\{\cdot\}$.

We apply Glasner's Theorem~\ref{thm:Glasner} in $\sfW$, concluding that $\wh{\iota}$ is HP and that $\wh{\pi}$ and $\wh{\pi^*}$ admit unique RIM sections. Applying Fact~\ref{fact:Levy_Background} and Proposition~\ref{Prop:RIM_Levy}, it follows that in $\sfV$, $\iota$ is HP and that $\pi$ and $\pi^*$ admit unique RIM sections. This concludes the proof of Theorem~\ref{thm:Main}.

\section{Further consequences and sharpness of the structure theorem}
\label{sec:consequences}

\subsection{$L^2$-spaces of the RIM sections}
\label{subsec:further-properties}

In the statement and proof of the next theorem, we take advantage of the fact that any equicontinuous extension of minimal flows has a unique RIM section \cite[Corollary~3.7]{G75}. More precisely, each fiber of an equicontinuous extension of minimal flows has the form $K/L$ for $K$ some compact Hausdorff group and $L$ a closed subgroup. The unique RIM section sends each point to the Haar measure of the corresponding fiber. 

\begin{prop}\label{rem:main.comment}

Considering the diagram built in the proof of Theorem \ref{thm:Main}, let $\nu$ and $\nu^*$ be the unique RIM sections for $\pi$ and $\pi^*$, respectively.  Then for each $y^* \in Y^*$,  $\theta^*(\nu^*_{y^*}) = \nu_{\theta(y^*)}$
 and 
the measure $\iota(\nu^*_{y^*})$ is
the Haar measure $\lambda_{y^*}$ on the fiber $\sigma^{-1}[y^*]$. 
For every $y^*\in Y^*$, the restriction
$$
\iota_{y^*}:=\iota|_{(\pi^*)^{-1}[y^*]}
$$
induces a pullback operator
$$
\iota_{y^*}^*:
L^2\bigl(\sigma^{-1}[y^*],\lambda_{y^*}\bigr)
\longrightarrow
L^2\bigl((\pi^*)^{-1}[y^*],\nu^*_{y^*}\bigr),
\qquad
b\longmapsto b\circ\iota_{y^*},
$$
which is a surjective isometry.
\end{prop}

\begin{proof}
    Fix $y^*\in Y^*$. Since $\iota\circ \nu^*\colon Y^*\to Z$ is a RIM section for the equicontinuous extension $\sigma$, we must have that $\iota(\nu^*_{y^*})$ is the Haar measure $\lambda_{y^*}$ on $\sigma^{-1}[y^*]$. For the remaining claims, work in the forcing extension $\sfW$, where the proposition is true by the ``moreover'' of \cite[Theorem~5.3]{Glasner2} (we will drop the hats on the maps in $\sfW$ to ease notation). Since $C(\wt{X})^\sfW$ is just the $\|\cdot\|_\infty$-norm completion of $C(\wt{X})^\sfV$, we can view $\Prob(\wt{X})^\sfV$ as a dense subspace of $\Prob(\wt{X})$, likewise for $X^*$, and hence we can continuously extend $\nu$ and $\nu^*$ to the corresponding unique sections in $\sfW$.  Since $\theta^*(\nu^*_{y^*}) = \nu_{\theta(y^*)}$ is true in $\sfW$, it must also be true in $\sfV$. Regarding the $L^2$ spaces, we use the fact that any $L^2$ space on a compact measure space is just the completion of the $L^2$ (semi)-norm on continuous functions. So in $\sfW$, the statement that $\iota^*_{y^*}$ is a surjective isometry is equivalent to the following two statements:
    \begin{itemize}
        \item 
        For all $f, g\in C(Z)^\sfW, \int (f-g)^2 \, d\lambda_{y^*} = \int (f\circ \iota - g\circ \iota)^2\, d\nu^*_{y^*}$
        \item 
        For all $h\in C(X^*)^\sfW$ and $\epsilon > 0$, there is $f\in C(Z)^\sfW$ with \newline $\int (f\circ \iota - h)^2\, d\nu^*_{y^*} < \epsilon$. 
    \end{itemize}
    The first item is clearly $\Pi_1$, so is also true in $\sfV$. For the second item, we can choose $f$ to come from any fixed $\|\cdot\|_\infty$-dense subalgebra of $C(Z)^\sfW$ (for instance $C(Z)^\sfV$), dropping the complexity of this statement to be $\Pi_1$ as well.  
\end{proof}

\subsection{Minimal tame flows admitting an invariant measure}
\label{subsec:amenable}

For a minimal $G$-flow $X$, let 
$h:X\to X_{\mathrm{eq}}$ denote its maximal equicontinuous factor map.

\begin{cor}\label{cor:amenable-mef-irred}
Let $(X,G)$ be a minimal tame flow admitting a $G$-invariant
regular Borel probability measure. Then $h$
is irreducible. In particular, this holds whenever $G$ is amenable.
\end{cor}

\begin{proof}
    Fix a $G$-invariant $\mu\in\Prob(X)$.
In the construction used in the proof of Theorem~\ref{thm:Main},
take $Q=\{\mu\}$ for $q\colon X\to\{*\}$.
This makes the RIM-shadow trivial, and since $q$ is open,
the O-shadow is trivial as well (Definition~\ref{def:basic}).

Thus, up to the natural identifications,
\[
  \wt{X}=X^*=X,\qquad Y=Y^*=\{*\},\qquad \pi=\pi^*=q.
\]
As $R(\iota)=S(q)$, we identify $\iota$ with $h$.
Thus $h$ is irreducible by Theorem~\ref{thm:Main}(5).
\end{proof}

\begin{remark}
When $X$ is metrizable, irreducibility implies that $h$ is
almost one-to-one. Thus Corollary~\ref{cor:amenable-mef-irred}
recovers the topological conclusion of
\cite[Corollary~5.4(2)]{Glasner2}.
Without metrizability, an irreducible map may have no
singleton fibres, so the conclusion cannot in general
be strengthened to almost one-to-one.
\end{remark}

In the proof of Corollary~\ref{cor:amenable-mef-irred},
RIM sections of $q$ correspond to $G$-invariant probabilities
on $X$. Hence, Theorem~\ref{thm:Main}(3) gives unique ergodicity,
recovering~\cite[Theorem~4.2]{HoffKru1}.
Let $\mu$ be the unique invariant proability measure on $X$ and let $\lambda=h_*\mu$. Proposition~\ref{rem:main.comment} gives a $G$-equivariant unitary isomorphism
$$h^*\colon L^2(\Xeq,\lambda)\longrightarrow L^2(X,\mu),\qquad f\longmapsto f\circ h,$$
as well as $h^*$ maps $L^\infty(\Xeq,\lambda)$ onto $L^\infty(X,\mu)$ (it is a normal trace-preserving $G$-equivariant $*$-isomorphism). Compare to \cite[Theorem~5.14(1)]{HoffKru2}.
\cite[Theorem~5.14(2)]{HoffKru2} shows that $h$ is proximal and left it open whether $h$ is strongly proximal.
Now, using Corollary \ref{cor:amenable-mef-irred}, we can provide a more complete description and note that $h$ is in fact highly proximal.

\subsection{Examples and sharpness}
\label{subsec:sharpness}
The fully split circle shows that the direct nonmetrizable
analogue of \cite[Theorem~5.3]{Glasner2} fails, even for
$G=\mathbb Z$. It explains both why almost one-to-one maps
must be replaced by HP maps and why $\pi$ in general is only HPI and not point distal.

Fix an irrational $\alpha\in\mathbb R$, and write
$\mathbb T=\mathbb R/\mathbb Z$.
Replace every $a\in\mathbb T$ by two consecutive points
$a^-,a^+$, in that order, and equip
$$X:=\{a^-,a^+:a\in\mathbb T\}$$
with the resulting circular order topology (cf. \cite[Lemma~2.11, Remarks~2.12, and Section~6.1]{Glasner3}.).
Define $h:X\longrightarrow\mathbb T$ by $h(a^\pm)=a$,
and $S:X\longrightarrow X$ by $S(a^\pm)=(a+\alpha)^\pm$.
The homeomorphism $S$ defines a $\mathbb Z$-action on $X$, and $h$ is a $\mathbb{Z}$-factor map. For distinct $a,b\in\mathbb T$, let $(a,b)$ denote the positively oriented open arc from $a$ to $b$. The sets
$$C(a,b):=\{a^+\}\cup h^{-1}[(a,b)]\cup\{b^-\}$$
form a clopen basis of $X$.

\begin{proposition}\label{prop:split-circle-properties}
The flow $X$ is nonmetrizable, minimal and tame.
The map $h$ is its maximal equicontinuous factor map; it is irreducible and every fiber has exactly two points. Moreover, $X$ has no distal points.
\end{proposition}

\begin{proof}
Minimality follows from \cite[Lemma~2.11(4)(c)]{Glasner3}, 
tameness follows from \cite[Theorem~4.5]{Glasner3}.    

Every nonempty open subset of $X$ contains $h^{-1}[J]$ for some nonempty open arc $J\subseteq\mathbb T$. Thus every nonempty open subset contains an entire $h$-fiber, so $h$ is irreducible. Since
$$h^{-1}(a)=\{a^-,a^+\} \qquad(a\in\mathbb T),$$
every point of $X$ has a distinct proximal companion.
Hence $X$ has no distal points.

An irreducible map with metrizable domain is almost one-to-one; 
see the discussion following \cite[Lemma~4.3]{BaZu}.
Since $h$ has no singleton fibers, $X$ is not metrizable.

Finally, every equicontinuous factor of $X$ glues proximal pairs and therefore is constant on the fibers of $h$. Since $h$ is a quotient map, every such factor factors through $h$. Its target is equicontinuous, so $h$ is the maximal equicontinuous factor map.
\end{proof}

To obtain the obstructions to stronger structure theorems,
we use two standard facts:
every minimal proximal flow of an abelian group is a singleton \cite[Section~6.2]{Glasner3}; factor maps between minimal flows send distal points to distal points \cite[Lemma~3.3 and p.~8]{AuslanderGreschonig2016}.

\begin{proposition}\label{prop:split-circle-obstructions}
    The flow $X$ has the following properties:
    \begin{enumerate}
        \item 
        There are no minimal $\mathbb Z$-flows $\widetilde X,Y$ and factor maps
        $$\xymatrix@C=3.5em{
        & \widetilde X \ar[dl]_{\eta} \ar[dd]^{\pi} \\
        X & \\ & Y}$$
        such that $\eta$ is proximal, $Y$ is proximal, and $\pi$ is point-distal.

        \item 
        In every diagram satisfying Theorem~\ref{thm:Main}, the map $\iota:X^*\to Z$ has no singleton fibers.
    \end{enumerate}
\end{proposition}

\begin{proof}
For (1), $Y$
would be a singleton since $\bbZ$ is strongly amenable (\cite[Section~6.2]{Glasner3}). 
Point-distality of $\pi$ would therefore give a distal point of $\widetilde X$.
Its image under $\eta$ would be a distal point of $X$ (\cite[Lemma~3.3 and p.~8]{AuslanderGreschonig2016}), contrary to Proposition~\ref{prop:split-circle-properties}.

For (2), strong amenability of $\bbZ$ forces
$Y^*$ is a singleton, so $Z$ is equicontinuous. 
Suppose that $\iota^{-1}(z)=\{x^*\}$ for some $z\in Z$.
Every point proximal to $x^*$ has the same image under
$\iota$, because $Z$ is distal, and must therefore
equal $x^*$. Thus $x^*$ is distal.
The factor map
$$\eta\circ\theta^*:X^*\longrightarrow X$$
would send $x^*$ to a distal point of $X$, again a contradiction.
\end{proof}

\noindent
\textbf{AI disclosure.} 
The authors met in Waterloo at the beginning of October 2026 and discussed the main ideas of the project. Then ChatGPT 5.6 was involved to perform a technical proof of the main result by following the human-made instructions (the strategy was to use Gelfand spectra and pass an obstruction in the nonmetrizable 
Glasner's diagram to metrizable factors, similarly to the proof of \cite[Theorem 4.2]{HoffKru1}, which is classic (cf. \cite{Ellis78}, \cite{GTWZ21}), but with more book-keeping).
Then, after couple of weeks, Claude Fable 5.2 gave an outline for a possible proof using countable elementary submodels of $H_\kappa$.

We have decided to completely reframe the argument using preflows, forcing, and absoluteness, as this simplified the argument. In particular, almost all writing is human generated, and the authors take full responsibility for the paper. 
\printbibliography
\end{document}